\documentclass{amsart}

\input xypic 
\input xy 
\xyoption{all} 
\usepackage{amssymb}
\usepackage{microtype} 

\usepackage{tikz-cd}

\usepackage{float}
\usepackage{graphicx}
\usepackage{xcolor}
\usepackage{accents}

\usepackage[bookmarksnumbered, bookmarksopen, 
colorlinks,citecolor=blue,linkcolor=blue,backref]{hyperref}

\newtheorem{theorem}{Theorem}[section]
\newtheorem{proposition}[theorem]{Proposition}
\newtheorem{lemma}[theorem]{Lemma}
\newtheorem{corollary}[theorem]{Corollary}

\theoremstyle{definition}

\newtheorem{remark}[theorem]{Remark}

\newtheorem{conjecture}[theorem]{Conjecture}

\newcommand{\Z}{\mathbb Z}

\newcommand{\R}{\mathbb R}

\newcommand{\Sq}{\operatorname{Sq}}

\makeatletter
\@ifundefined{subjclassname@2020}{\@namedef{subjclassname@2020}{2020 Mathematics Subject Classification}}{}
\makeatother
\hypersetup{pdfauthor={Ruizhi Huang, Jie Wu, Juxin Yang},pdftitle={Counterexamples to the Barratt conjecture at the prime two}}

\begin{document}

\title[Counterexamples to the Barratt conjecture]
{Counterexamples to the Barratt conjecture at~the~prime~two}

\author{Ruizhi Huang} 
\address{State Key Laboratory of Mathematical Sciences \& Institute of Mathematics, Academy of Mathematics and Systems Science, Chinese Academy of Sciences, Beijing 100190, China
	\newline
	\indent School of Mathematical Sciences, University of Chinese Academy of Sciences, Beijing 100049, China} 
\email{huangrz@amss.ac.cn} 
   \urladdr{https://sites.google.com/site/hrzsea/}

\author{Jie Wu}
\address{Beijing Institute of Mathematical Sciences and Applications, No. 544 Hefangkou Village, Huaibei Town, Huairou District, Beijing 101408, China}
\email{wujie@bimsa.cn}

\author{Juxin Yang}
\address{School of Mathematical Sciences, Dalian University of Technology, No. 2 Linggong Road, Ganjingzi District, Dalian, Liaoning 116024, China
    \newline
    \indent Department of Mathematics, Stockholm University, SE-106 91 Stockholm, Sweden}
\email{juxinyanghomotopy@gmail.com}

\dedicatory{In memory of Frederick Ronald Cohen (1945--2022)}
\date{}

\begin{abstract}
Let $r\geq2$ and $P^m(2^r)=S^{m-1}\cup_{2^r}e^m$.
We prove that $\mathrm{id}_{P^9(2^r)\wedge\mathbb HP^2}$ has order $2^r$
and that $\pi_{54}(P^9(2^r)\wedge\mathbb HP^2)$ has exponent $2^{r+2}$.
Thus the Barratt conjecture fails at the prime two.
By combining a fourfold Samelson product with an Adams differential
for an extended square, we obtain four-cell counterexamples of
arbitrarily high connectivity. Moreover, for each fixed $m\geq4$
we prove that the number of
$\Z/2^{r+2}$-summands in $\pi_k(P^m(2^r)\wedge\mathbb HP^2)$ grows
at least exponentially along an arithmetic progression.
\end{abstract}

\maketitle
\setcounter{tocdepth}{2}
\tableofcontents

\section{Introduction}

Let $X$ be a connected based CW complex. If $p^r\mathrm{id}_{\Sigma^2 X}=0$
for a prime $p$ and $r\geq1$, then $p^r$ annihilates the image of
suspension in $\pi_k(\Sigma^2 X)$. How large can the orders of
elements outside the image of suspension be?

In 1960, Barratt studied spaces of finite characteristic and obtained
bounds on the orders of homotopy classes depending on dimension
\cite[Section~2]{Ba60}. In the case of a double suspension, Barratt
asked whether a single integer would suffice in all dimensions
\cite[p.~1]{CMN79}. In their report for the 1978 Aarhus symposium,
Cohen, Moore and Neisendorfer recorded a more precise conjecture of
Barratt \cite[Section~5(d)]{CMN79}.

\begin{conjecture}[Barratt conjecture]\label{conj:B}
If $p^r\mathrm{id}_{\Sigma^2 X}=0$, then
\[
 p^{r+1}\pi_k(\Sigma^2 X)=0\quad\text{for all }k.
\]
\end{conjecture}

Write $\psi_m$ for the $m$th power map on a double loop space.
In his 1985 lectures on classical homotopy theory, Cohen recorded
Barratt's proposal to obtain the bound in Conjecture~\ref{conj:B}
in all dimensions by a single nullhomotopy
\cite[p.~51]{Co87}. See also \cite[Section~3]{Le08} and
\cite[p.~369]{Th08}.

\begin{conjecture}[Strong Barratt conjecture]\label{conj:SB}
If $p^r\mathrm{id}_{\Sigma^2 X}=0$, then
\[
 \psi_{p^{r+1}}:\Omega^2\Sigma^2 X\longrightarrow\Omega^2\Sigma^2 X
 \quad\text{is null homotopic}.
\]
\end{conjecture}

More generally, for a map $f:\Sigma^2 X\to B$ of order $p^r$, one
asks whether $p^{r+1}$ annihilates the image of $f_*$ on homotopy
groups, or even whether $\psi_{p^{r+1}}\circ\Omega^2 f$ is null
homotopic \cite[pp.~2231--2232]{GW06}. For a map $f:\bigvee_I S^n\to B$
of order $2^r$, Cohen stated the bound $2^{r+1}$ for $\Omega^2f$
and the sharper bound $2^r$ for even $r$ \cite[Lemma~13.2]{Co87}.
For $f:S^n\to B$ of order $p^r$ with $n\geq2$, we prove directly
in Remark~\ref{rem:spheres} that
$\psi_{2^{r+1}}\circ\Omega^2 f\simeq *$ at $p=2$ and
$\psi_{p^r}\circ\Omega^2 f\simeq *$ at $p\geq5$.

Let $P^m(p^r)=S^{m-1}\cup_{p^r}e^m$.
Cohen, Moore and Neisendorfer studied power maps on iterated loop
spaces of $P^m(p^r)$ at odd primes and proposed the power
$p^{r+1}$ on $\Omega^2P^m(p^r)$ after Theorem~14 of \cite{CMN79}.
For $p\geq5$ and $m\geq 4$, Neisendorfer proved the corresponding
bound \cite[Theorem~0.1]{Ne87}.
At the prime two, Theriault proved that the homotopy exponent of
$P^m(2^r)$ is $2^{r+1}$ for $m\geq4$ and $r\geq6$
\cite[Theorem~1.1]{Th08}.

For $m\geq4$ and $r\geq2$ we show that smashing $P^m(2^r)$ with
the quaternionic projective plane $\mathbb HP^2$ preserves the order
of the identity and produces elements of order $2^{r+2}$ in homotopy.
Write $\exp G$ for the exponent of a group $G$. For $d\geq6$ and $r\geq1$ let
\[
                   X_d(2^r)=P^{d-4}(2^r)\wedge\mathbb HP^2.
\]

\begin{theorem}\label{thm:main}
Let $r\geq2$ and $d\geq6$. Then $\mathrm{id}_{X_{d+2}(2^r)}$ has order $2^r$.
For $d=11,19$ or $d\equiv23,24\pmod{32}$ we have
\[
                  \exp\pi_{4d+10}(X_{d+2}(2^r))=2^{r+2}.
\]
In particular, for each such $d$ the group $\pi_{4d+10}(X_{d+2}(2^r))$
has a direct summand isomorphic to $\Z/2^{r+2}$.
\end{theorem}

For example, at $r=2$ we obtain
\[
 \exp\pi_{54}(P^9(4)\wedge\mathbb HP^2)
 =\exp\pi_{86}(P^{17}(4)\wedge\mathbb HP^2)=16.
\]
In the cases of the exponent formula, $\psi_{2^{r+1}}$ acts
nontrivially on $\pi_{4d+8}(\Omega^2X_{d+2}(2^r))$. Thus we obtain
counterexamples of arbitrarily high connectivity to
Conjectures~\ref{conj:B} and \ref{conj:SB} for every $r\geq2$.
For $p=2$ and $r=1$ the hypothesis forces $\Sigma^2X\simeq *$
by Proposition~\ref{prop:two}.

For the upper bound in Theorem~\ref{thm:main} we apply the power map
theorem of Grbi\'c and Wu \cite[Theorem~1.3(1)]{GW06} to the seventh
James stage. For the lower bound we construct
$x\in\pi_{4d+10}(X_{d+2}(2^r))$ from a fourfold Samelson product in
Section~\ref{sec:homology}. We choose $x$ so that the word $ccab$
has coefficient one in the mod~two Hurewicz image of the adjoint
of $x$, where $a,b,c$ come from the three lowest cells of
$X_{d+1}(2^r)$ in increasing order of dimension.

Suppose $2^{r+1}x=0$. Then the adjoint of $x$ extends over
$P^{4d+10}(2^{r+1})$. We apply the second James--Hopf map to the
extension and reduce a Moore factor modulo two. In Section~\ref{sec:words}
we recover the coefficient of $ccab$ from the second James
projection. The key point is that the image of the
stable quaternionic Hopf map $\nu$ in the mod~$2^r$ Moore spectrum
has order divisible by four.

For $d\equiv23,24\pmod{32}$ the first James projection after reduction
has Adams filtration at least four. In Section~\ref{sec:filtration}
we show that the two projections then force a class of filtration
zero to survive to $E_3$ in the Adams spectral sequence of an extended
square. In Section~\ref{sec:square} we use the attaching map $\nu^2$
to show that every candidate supports a nonzero $d_2$. For $d=11,19$
we obtain the same contradiction after correcting the first James
projection by a map of word length one (Section~\ref{subsec:small}).

In Corollary~\ref{cor:scan} we show that $\psi_{2^{r+1}}$ is null
on the third configuration stage and essential on the fourth
whenever we obtain the exponent formula in Theorem~\ref{thm:main}.
For $d=11$ we lift past the fifth quotient by separating the
labels into two sets (Lemma~\ref{lem:fourth}).

For fixed $d$ and $r$, how often does $\Z/2^{r+2}$ occur as a direct summand
of $\pi_*(X_{d+2}(2^r))$? Following the work of Huang and Wu on the growth
of torsion in homotopy groups \cite[Theorem~1.6]{HW20}, we give
a lower bound for the multiplicity in individual degrees.
Write $[z^l]$ for the coefficient of $z^l$.

\begin{theorem}\label{thm:fixed}
Let $r\geq2$ and $d\geq6$. For $D>d$ define
\[
       R_D=[z^{D-d}]\frac{1}{1-z^{2d+4}-z^{2d+5}}.
\]
If $D\equiv23,24\pmod{32}$, then $\pi_{4D+10}(X_{d+2}(2^r))$
contains a direct summand isomorphic to $(\Z/2^{r+2})^{R_D}$.
Moreover $R_D\sim c_d\lambda_d^{D-d}$ as $D\to\infty$, where
$c_d>0$ and
$\lambda_d>1$ satisfies $\lambda_d^{2d+5}=\lambda_d+1$.
\end{theorem}

For example, let $d=6$ and $D=23+32j$ with $j\geq0$.
Choosing one factor $z^{17}$ and $2j$ factors $z^{16}$ in
$(z^{16}+z^{17})^{1+2j}$ gives $R_D\geq1+2j$. Hence
$\pi_{102+128j}(P^4(2^r)\wedge\mathbb HP^2)$ contains
$(\Z/2^{r+2})^{1+2j}$ as a direct summand.

For each fixed $d\geq6$ we have $R_D>0$ for all sufficiently large $D$.
Thus every $P^m(2^r)\wedge\mathbb HP^2$ with $m\geq4$ and $r\geq2$
is a counterexample to both conjectures.
For the additional counterexamples in Theorem~\ref{thm:fixed}
we obtain only a lower bound on the exponent. The existence of a
uniform exponent for a fixed $X_{d+2}(2^r)$ remains open.

In Section~\ref{sec:fixed} we use Spanier--Whitehead duality to
produce shifts of $2d+4$ or $2d+5$ per pair of smash factors.
Wu's decomposition \cite[Theorem~1.6]{Wu98} allows us to realize
all $R_D$ ordered choices with total shift $D-d$ simultaneously.
In Corollary~\ref{cor:gap} we obtain an exponential lower bound in
at least one of every $124$ consecutive sufficiently large degrees.

\bigskip
\noindent\begin{minipage}{\linewidth}
\noindent{\bf Acknowledgements.}
Ruizhi Huang was supported in part by the National Natural Science Foundation of China (Grant nos. 12331003 and 12288201) and the National Key R\&D Program of China (No. 2021YFA1002300).

\bigskip
\noindent{\bf Use of artificial intelligence.}
The authors used generative AI tools to assist in developing mathematical results and proofs and in drafting the manuscript. They take full responsibility for its content and final form.
\end{minipage}

\section{Spherical classes in the homology of a loop space}\label{sec:homology}

Unless otherwise stated, we assume $r\geq2$, use mod~two homology
and localize stable maps at two.
For connected $V$ let $J_nV$ denote the $n$th stage of the James
construction $JV\simeq\Omega\Sigma V$ \cite{Ja55}. We test maps
from $J_nV$ into a loop space on the word map $V^{\times n}\to J_nV$.
Indeed, after suspension the smash summand on the first $j$ coordinates
maps to $\Sigma J_jV$ by a section of the $j$th quotient for $1\leq j\leq n$.
The wedge of the sections is an integral homology equivalence
between simply connected spaces, hence a homotopy equivalence.
The wedge over all $j\geq1$ gives the same test on $JV$.

Let $\mathbb S$ denote the sphere spectrum and write
$\pi_j^S=\pi_j\mathbb S$.
In stable maps and smash products with spectra we suppress
$\Sigma^\infty$ for spaces. We write $[B,V]_{\rm st}$ for the
group of stable maps from $B$ to $V$ and $\pi_j^S V=[S^j,V]_{\rm st}$.
For $m\geq2$ let
\[
 M_m=\operatorname{cofib}(m:\mathbb S\to\mathbb S),\quad
 C=\operatorname{cofib}(\nu:S^3\to\mathbb S),
\]
so $\Sigma^\infty\mathbb HP^2\simeq\Sigma^4 C$.

\subsection{The order of the identity and an upper bound}

\begin{proposition}\label{prop:two}
If $2\mathrm{id}_{\Sigma^2X}=0$, then $\Sigma^2X$ is contractible.
\end{proposition}

\begin{proof}
Suppose $\Sigma^2X$ is noncontractible. By simple connectivity
$\widetilde H_*(\Sigma X;\Z)\ne0$. Since $2\mathrm{id}_{\Sigma^2X}=0$,
multiplication by two kills $\widetilde H_*(\Sigma X;\Z)$. Choose
a nonzero $x\in\widetilde H^k(\Sigma X;\mathbb F_2)$ of least degree.
Since $2\mathrm{id}_{\Sigma^2X}$ is null, the inclusion of
$\Sigma^2X$ in the cofiber $\mathbb RP^2\wedge\Sigma X$
admits a retraction $h$.
If $t$ generates $H^1(\mathbb RP^2;\mathbb F_2)$, minimality of
$k$ forces $h^*(\Sigma x)=t\otimes x$.
Choose $j$ maximal with $\Sq^j x\ne0$. By stability and the Cartan
formula,
\[
 0=h^*\Sq^{j+1}(\Sigma x)=\Sq^{j+1}(t\otimes x)
     =t^2\otimes\Sq^j x\ne0,
\]
a contradiction.
\end{proof}

\begin{lemma}\label{lem:upper}
For $d\geq6$, $\mathrm{id}_{X_{d+2}(2^r)}$ has order $2^r$ and
$2^{r+2}\pi_k(X_{d+2}(2^r))=0$ for $k\leq 8d$.
\end{lemma}

\begin{proof}
For $r\geq2$ we fix a multiplication on $M_{2^r}$ with
unit $i:\mathbb S\to M_{2^r}$ \cite[Theorem~2(a)]{Ok84}.
Since $2^ri=0$, the unit law gives $2^r\mathrm{id}_{M_{2^r}}=0$.
Hence $2^r$ kills the stable identity of
$\Sigma^\infty X_{d+2}(2^r)\simeq\Sigma^{d+1}(M_{2^r}\wedge C)$.

By Serre's theorem the positive homotopy groups of $X_{d+2}(2^r)$
are finite $2$-groups, since the reduced integral homology consists
of finite $2$-groups. Thus $X_{d+2}(2^r)$ is already $2$-local.
Freudenthal gives injectivity of stabilization on self-maps by
$d$-connectivity and $d+6\leq2d$. Hence
$2^r\mathrm{id}_{X_{d+2}(2^r)}=0$, and
$H_{d+1}(X_{d+2}(2^r);\Z)\cong\Z/2^r$ gives the reverse divisibility.

Apply \cite[Theorem~1.3(1)]{GW06} with $p=t=2$ to the inclusion
$X_{d+1}(2^r)\to JX_{d+1}(2^r)$ adjoint to $\mathrm{id}_{X_{d+2}(2^r)}$.
The $2^{r+2}$th power on $JX_{d+1}(2^r)$ is null homotopic on
$J_7X_{d+1}(2^r)$. The first relative cells occur in dimension $8d$,
so $2^{r+2}\pi_k(X_{d+2}(2^r))=0$ for $k\leq8d$.
\end{proof}

\begin{remark}\label{rem:spheres}
Let $f:S^n\to B$, $n\geq2$, satisfy $p^rf=0$ with $p\ne3$, and let
$a:S^{n-1}\to\Omega B$ be adjoint to $f$.
The graded Jacobi identity and bilinearity give
\[
           3[[a,a],a]=p^r[[a,a],a]=0.
\]
Thus $[[a,a],a]=0$. On $(S^{n-1})^{\times l}$ let $a_i$ denote
$a$ after projection onto the $i$th coordinate. The subgroup
generated by the $a_i$ has nilpotency class at most two. Indeed,
a triple commutator with distinct coordinates factors through
$[[a,a],a]$, and a repeated coordinate introduces the reduced
diagonal of $S^{n-1}$. The elements $a_i$ and $[a_i,a_j]$ have order
dividing $p^r$. Write $m=2^{r+1}$ for $p=2$ and $m=p^r$ for
$p\geq5$. Since $p^r$ divides both $m$ and $\binom m2$, the
class-two power formula gives $(a_1\cdots a_l)^m=1$.
Since $\Omega f$ restricts to $a_1\cdots a_l$ on each word map,
the James splitting gives $(\Omega f)^m\simeq *$. Looping gives
$\psi_m\circ\Omega^2 f\simeq *$.
\end{remark}

\subsection{A coefficient of the Hurewicz image}

Through Section~\ref{sec:power} we assume $d\geq11$ unless otherwise
specified and write
\[
 e=2d+2,\quad k=4d+10,\quad
 A=\Sigma^{d-4}\mathbb HP^2.
\]
We use the cofibration
\begin{equation}\label{eq:cofib}
 A\xrightarrow{2^r} A\xrightarrow{j}X_{d+1}(2^r)\xrightarrow{p}\Sigma A.
\end{equation}
In particular, $\Sigma^\infty X_{d+1}(2^r)\simeq\Sigma^d M_{2^r}\wedge C$.
Let $a,b,c,z$ denote the cellular generators of $\widetilde H_*(X_{d+1}(2^r))$
in dimensions $d,d+1,d+4,d+5$, respectively. By the Bott--Samelson
theorem \cite{BS53}, $H_*(JX_{d+1}(2^r))$ is the tensor algebra on
$a,b,c,z$. The generators $a,c$ come from $A$, and $p$ sends
$b,z$ to the generators of $\widetilde H_*(\Sigma A)$.

For every $d\geq6$ and $m\geq2$ let
\[
 h_m:\pi_m(X_{d+2}(2^r))\longrightarrow H_{m-1}(JX_{d+1}(2^r))
\]
denote the composite of adjunction and the mod~two Hurewicz
homomorphism. For a word $v$, we denote the coefficient of $v$ in
$y$ by $y_v$. We use the Adams grading
\[
 E_2^{s,t}(V)=\operatorname{Ext}^{s,t}_{\mathcal A}
       (H^*(V;\mathbb F_2),\mathbb F_2)
\]
for spectra $V$, where $\mathcal A$ is the mod~two Steenrod algebra.
We shall use the following vanishing condition.
\begin{equation}\label{eq:three}
 E_2^{3,t}(\mathbb S)=0\quad(t=e+2,e+6,e+10).
\end{equation}

\begin{theorem}\label{thm:criterion}
Suppose $r\geq2$, $d\geq11$, $d\equiv0,3\pmod4$ and \eqref{eq:three} holds.
For every $x\in\pi_k(X_{d+2}(2^r))$ we have
\[
           2^{r+1}x=0\quad\Longrightarrow\quad h_k(x)_{ccab}=0.
\]
For some $x$ we have $h_k(x)_{ccab}=1$.
In particular, $\exp\pi_k(X_{d+2}(2^r))=2^{r+2}$.
\end{theorem}

\begin{lemma}\label{lem:class}
For $d\geq11$ there exists $x\in\pi_k(X_{d+2}(2^r))$ with $h_k(x)_{ccab}=1$.
\end{lemma}

\begin{proof}
We construct two maps on $P^{k-1}(2^r)$ agreeing on $S^{k-2}$.
Only one contributes to the coefficient of $ccab$.

Work integrally and write $\iota:\mathbb S\to C$ for the bottom
inclusion. Cancelling the two identical restrictions along $\iota$
gives a factorization
\[
 C\xrightarrow{\mathrm{pinch}}S^4\xrightarrow{\delta}C^{\wedge2},
 \quad \delta\circ\mathrm{pinch}=1_C\wedge\iota-\iota\wedge1_C .
\]
By the homotopy cofiber property we can choose the homotopy from
the difference to $\delta\circ\mathrm{pinch}$ to restrict to the
chosen cancellation. The degrees $1,-1$ on the two four-cells
determine $\delta$ since $\pi_4^S=0$ and the next cell has dimension eight.
Thus interchanging the factors sends $\delta$ to $-\delta$.

Place two copies of $\delta$ in positions $(1,3)$ and $(2,4)$
of $C^{\wedge4}$ and suspend $4d$ times to obtain $\varphi$.
Smash $\varphi$ with $M_{2^r}$ in the first position to obtain
$\varphi'$. Both stable maps have unique realizations
\[
 \varphi:S^{k-2}\to A^{\wedge4},\quad
 \varphi':P^{k-1}(2^r)\to X_{d+1}(2^r)\wedge A^{\wedge3}
\]
by Freudenthal, since both targets are $(4d-1)$-connected and
$k-1=4d+9\leq 2(4d-1)$. In particular
$\varphi'|_{S^{k-2}}=(j\wedge1^{\wedge3})\varphi$.
The permutations $(12)(34)$ and $(13)(24)$ fix $\varphi$.
Indeed, $(12)(34)$ interchanges two copies of $S^4$ and $(13)(24)$
negates both copies of $\delta$. Both permutations preserve the
orientation of the suspension coordinates.

Write $L=[[[1,2],3],4]$ and $M=[[1,2],[3,4]]$ for the Samelson
products of the inclusion $A\to JA$, with the inputs numbered
in $A^{\wedge4}$. Antisymmetry and the Jacobi identity give
\[
 L(12)=-L,\quad M=L-L(34),\quad M(13)(24)=-M.
\]
Permutations act by precomposition. Since $A$ is a suspension,
commutators with a repeated input vanish on $A^{\times4}$, and
the projection to $A^{\wedge4}$ splits after suspension.
As $(34)\varphi=(12)\varphi$ and $(13)(24)\varphi=\varphi$, we obtain
\[
          2L\varphi=M\varphi,\quad 4L\varphi=0.
\]

Since $4\mid 2^r$, extend $L\varphi$ to
$\lambda:P^{k-1}(2^r)\to JA$. Define
$L':X_{d+1}(2^r)\wedge A^{\wedge3}\to JX_{d+1}(2^r)$
by the same iterated Samelson product as $L$, using $1,j,j,j$
followed by the inclusion in $JX_{d+1}(2^r)$. Then $L'\varphi'$
and $J(j)\lambda$ agree on $S^{k-2}$. Exactness gives
$\widetilde x:S^{k-1}\to JX_{d+1}(2^r)$ with
\[
       \widetilde x\circ\mathrm{pinch}
                    =L'\varphi'-J(j)\lambda
           \quad\text{in }[P^{k-1}(2^r),JX_{d+1}(2^r)].
\]
Let $x$ be adjoint to $\widetilde x$.

The pinch map induces an isomorphism in mod~two homology in
degree $k-1$. No word in the image of $J(j)_*$ contains $b$.
In $\varphi'_*$ the first position alone can contribute $b$.
Among the eight terms in the left iterated commutator, only
the reverse order $4321$ moves the first input to the last
position. The input $bacc$ occurs once by the choice of $\delta$.
Hence $h_k(x)_{ccab}=1$.
\end{proof}

We now verify \eqref{eq:three} for the two progressions in
Theorem~\ref{thm:main} and estimate the number of exceptions.

\begin{lemma}\label{lem:stems}
Both $d=23+32j$ and $d=24+32j$ satisfy \eqref{eq:three} for every
$j\geq0$. Among $d\leq N$ with $d\equiv3\pmod4$, at most
$O((\log N)^2)$ integers fail \eqref{eq:three}. For $d\equiv0\pmod4$
the corresponding bound is $O((\log N)^3)$.
\end{lemma}

\begin{proof}
By \cite[(1.1) and Theorem~1.2]{Li08}, in filtrations one to three
the sphere $E_2$-term is generated by $h_i$ of bidegree $(1,2^i)$
and $c_i$ of bidegree $(3,11\cdot2^i)$, with $h_i h_{i+1}=0$.
Hence the internal degree of a nonzero class in filtration three
has at most three ones in binary. For $d=23+32j$ and $24+32j$ the
internal degrees $t$ in \eqref{eq:three} satisfy
\[
                 t-64j\in\{50,52,54,56,58,60\}.
\]
Only $50,52,56$ have at most three ones in the last six positions.
Each has exactly three, so $j=0$ would be necessary. Each product
then contains $h_4h_5$, and none of $50,52,56$ equals $11\cdot2^i$.

Up to $2N+12$ there are $O((\log N)^3)$ integers with at most
three ones. Each excludes at most three values of $d$. If $8\mid e$,
the last three digits of $e+2,e+6,e+10$ contain at least one
nonzero digit, leaving at most two further positions to choose.
\end{proof}

\section{Moore spaces and the second James projection}\label{sec:filtration}

Suppose $2^{r+1}x=0$ for $x\in\pi_k(X_{d+2}(2^r))$.
The adjoint of $x$ extends to a map
$f:P^k(2^{r+1})\to JX_{d+1}(2^r)$. We apply the second James--Hopf
map to $f$ and use the pinch $p$ in \eqref{eq:cofib} on the second
letter of each pair. For $m\in\{2,2^r\}$ let
\[
 W_m=X_{d+1}(m)\wedge\Sigma A,\quad
 \Sigma^\infty W_m\simeq\Sigma^{e-1}(M_m\wedge C^{\wedge2}).
\]
Let $\rho:W_{2^r}\to W_2$ be induced by the
reduction $P^{d-3}(2^r)\to P^{d-3}(2)$ of degrees one and $2^{r-1}$
on the bottom and top cells, respectively.
Write $H_i:JV\to J(V^{\wedge i})$ for the James--Hopf map, ordering
the increasing $i$-tuples lexicographically from the first position.
Let $r_i:\Sigma^\infty JV\to\Sigma^\infty V^{\wedge i}$ be the
$i$th James projection, given by the stable sum over the same subwords.
For
\begin{equation}\label{eq:mapg}
 g=J\big(\rho(1\wedge p)\big)H_2 f:P^k(2^{r+1})\longrightarrow JW_2
\end{equation}
the subword formula gives
\[
            r_1\Sigma^\infty g=\rho(1\wedge p)r_2\Sigma^\infty f.
\]
We use the factorization through $\rho$ to bound the Adams filtration
of $r_1\Sigma^\infty g$. We then pass to $r_2\Sigma^\infty g$,
from which we recover $h_k(x)_{ccab}$ in Section~\ref{sec:words}.

\subsection{Reduction of the Moore factor}

Write $H=H\mathbb F_2$ and $I=\operatorname{fib}(\mathbb S\to H)$.
For a finite complex $B$ and a spectrum $V$ we use the Adams filtration
\[
 F^s[B,V]_{\rm st}
 =\operatorname{im}\big([B,I^{\wedge s}\wedge V]_{\rm st}
                                  \to[B,V]_{\rm st}\big).
\]
In the Adams spectral sequence the differential
$d_j$ has bidegree $(j,j-1)$. For the connective spectra of finite
type below the mod~two Adams spectral sequence converges to the
$2$-completion \cite[Chapter~2]{Ra86}, which leaves finite
$2$-groups unchanged.

\begin{lemma}\label{lem:reduction}
Under \eqref{eq:three} we have
\[
 \rho_*[P^k(2^{r+1}),W_{2^r}]_{\rm st}
       \subseteq F^4[P^k(2^{r+1}),W_2]_{\rm st}.
\]
\end{lemma}

\begin{proof}
The Spanier--Whitehead dual of $P^k(2^{r+1})$ is $\Sigma^{-k}M_{2^{r+1}}$. Hence
\[
 [P^k(2^{r+1}),W_{2^r}]_{\rm st}\cong
 \pi_{e+7}(M_{2^{r+1}}\wedge M_{2^r}\wedge C^{\wedge2}).
\]
Since duality in the source commutes with smashing the target
with $I^{\wedge s}$, the isomorphism preserves filtration.
Since $r\geq2$, $\Sq^1$ vanishes on $H^*(M_{2^r})$, so
$H^*(M_{2^r})$ splits over $\mathcal A$ in degrees zero and one. The cell
dimensions of $M_{2^{r+1}}\wedge C^{\wedge2}$ are $0,1,4,5,8,9$,
with repetitions. Subtracting cell dimensions from $e+7$ gives
the following sphere stems for $h=e-2,e+2,e+6$.
\[
\begin{array}{c|c|c}
 \text{Cell of }M_{2^r} & \text{Stems}&\text{Filtrations to exclude}\\ \hline
 0 & h,\;h+1 &0,1,2,3\\
 1 & h-1,\;h &0,1,2
\end{array}
\]
The difference in the last column comes from the reduction
$M_{2^r}\to M_2$, which kills the upper cell in mod~two homology.

We first show $E_2^{2,h+2}(\mathbb S)=0$. Otherwise by
\cite[Theorem~1.2]{Li08} there is a nonzero product $h_jh_i$ with
\[
 h+2=2^j+2^i,\quad 1\leq j\leq i,\quad i\geq4,\quad i\ne j+1.
\]
For $j\ne2$ we have $h_1h_jh_i\ne0$ in degree $h+4$,
contrary to \eqref{eq:three}. For $j=2$ we have $h=2^i+2$.
If $h=e+2,e+6$, then $h_0^2h_i\ne0$ in degree $h$.
If $h=e-2$, then $i\geq5$ and $h_1h_3h_i\ne0$ in degree $e+6$.
Both possibilities contradict \eqref{eq:three}.

In the even stem $h$, filtration one vanishes by parity, and
every filtration three class is divisible by $h_0$ since $h+3$
is odd and greater than $11$. In either odd stem $l=h\pm1$,
filtration one or two requires $l+1=2^i$. Then $h_1h_i$ for $l=h-1$
or $h_{i-1}^2$ for $l=h+1$ would be nonzero in $E_2^{2,h+2}(\mathbb S)$.
Filtration three in stem $h+1$ vanishes by \eqref{eq:three}, and
filtration zero vanishes in all positive stems.

The cellular differentials vanish modulo two, so the Ext exact
sequences of the skeleta give the vanishings in the table.
In particular the source has filtration at least three.
On cohomology the reduction factors through the degree zero
summand of $H^*(M_{2^r})$. The first row therefore implies that
$\rho_*$ vanishes on $E_2$ in filtration three and hence on
$F^3/F^4$.
\end{proof}

\subsection{Passage to the extended square}

For a spectrum $V$ let $D_2V=(V^{\wedge2})_{hC_2}$ be the extended
square, where the cyclic group $C_2$ acts by transposition.
Write $j_V:V^{\wedge2}\to D_2V$ for the inclusion of a fibre.

\begin{lemma}\label{lem:comparison}
Let $V$ be a connected CW complex, $B$ a finite complex and
$g:B\to JV$. For $s\geq2$ we have
\[
 r_1\Sigma^\infty g\in F^s[B,V]_{\rm st}
 \quad\Longrightarrow\quad
 j_Vr_2\Sigma^\infty g\in F^{s-1}[B,D_2V]_{\rm st}.
\]
\end{lemma}

\begin{proof}
For a spectrum $E$ write $\widetilde P_2(E)$ for the reduced
second stage of the Goodwillie tower of
$E\mapsto\Sigma^\infty\Omega^\infty E$. We use the natural fibre
sequence \cite[Section~1.1]{KM13}
\[
 D_2 E\longrightarrow\widetilde P_2(E)\longrightarrow E .
\]

Let $E_i=I^{\wedge i}\wedge\Sigma^\infty V$. Since the unit
$H\to H\wedge H$ splits, $E_i\to E_{i-1}$ induces zero on homology.
By \cite[Proposition~1.3]{KM13} so does $D_2E_i\to D_2E_{i-1}$.
For $1\leq i\leq s$ factor the map induced by $E_i\to E_{i-1}$
through the homotopy pushout
\[
 \widetilde P_2(E_i)\longrightarrow
 N_i=\widetilde P_2(E_i)\cup^h_{D_2 E_i}D_2 E_{i-1}
 \longrightarrow \widetilde P_2(E_{i-1}).
\]
The pushout yields a fibre sequence
$D_2 E_{i-1}\to N_i\to E_i$. For $2\leq i\leq s$ the composite
\[
 N_i\longrightarrow\widetilde P_2(E_{i-1})\longrightarrow N_{i-1}
\]
induces zero on homology. Indeed, $N_i\to E_{i-1}$ factors through
$E_i\to E_{i-1}$. By exactness the image of $H_*(N_i)$ in
$H_*(\widetilde P_2(E_{i-1}))$ lies in the image of $H_*(D_2E_{i-1})$.
The composite $D_2E_{i-1}\to N_{i-1}$ factors through $D_2E_{i-2}$
and induces zero on homology.

A map inducing zero on mod~two homology becomes null after
extension of scalars to $H$, since every $H$-module is a wedge of
suspensions of $H$. Thus $N_i\to N_{i-1}$ lifts to $I\wedge N_{i-1}$.
The $s-1$ lifts give filtration at least $s-1$ for
\[
 \widetilde P_2(E_s)\longrightarrow N_s\longrightarrow\cdots
 \longrightarrow N_1\longrightarrow\widetilde P_2(E_0).
\]
We identify the two projections of the composite
\[
 \Sigma^\infty JV\longrightarrow\Sigma^\infty\Omega^\infty E_0
                    \longrightarrow\widetilde P_2(E_0)
\]
under the splitting induced by the unit $V\to\Omega^\infty E_0$.
The first arrow comes from the multiplicative extension of the
unit, and the projection onto $E_0$ comes from the counit.

We use the multiplication on the Goodwillie tower of
$\Sigma^\infty_+\Omega^\infty$ from \cite[Definition~3.5, Lemma~3.6 and Theorem~3.8]{KM13}. At stage two the product tower is the
homotopy limit of the smash products of stages $b,c$ with $b+c\leq2$.
The unit and augmentation split off the sphere at every stage.
For two reduced factors the product vanishes at stage one, and at
stage two only $(b,c)=(1,1)$ contributes. On homotopy orbits the
product of the first layers is the canonical identification
$(E_0^{\wedge2})_{hC_2}\simeq D_2E_0$. Restriction to a point of
the contractible space $\mathcal C_\infty(2)$ of two little cubes
gives ordinary multiplication. Thus on reduced factors we obtain
the smash square of the counit followed by
$E_0^{\wedge2}\xrightarrow{j_V}D_2E_0\to\widetilde P_2(E_0)$.
Products of three reduced factors vanish since the first two
already project to zero at stage one.

On the word map $V^{\times n}\to JV$ expand
$\prod_{i=1}^n(1+(v_i-1))$ in the suspension ring spectrum with
disjoint basepoint. Each $v_i-1$ maps into the section and projects
to the $i$th coordinate in $E_0$. The quadratic terms give
$\sum_{i<j}j_V(v_i\wedge v_j)$ in the fibre. The word maps detect
stable maps out of $JV$ by the James splitting, so the projections
are $r_1$ and $j_Vr_2$.

By adjunction the hypothesis on $r_1\Sigma^\infty g$ gives a lift
of $B\to JV\to\Omega^\infty E_0$ to $\Omega^\infty E_s$. By
naturality the map from $\Sigma^\infty B$ to $\widetilde P_2(E_0)$
therefore factors through $\widetilde P_2(E_s)$. Projection to the
fibre gives the assertion.
\end{proof}

\subsection{A necessary condition in filtration zero}

Recall that $\Sigma^\infty\Sigma W_2\simeq\Sigma^e(M_2\wedge C^{\wedge2})$.
On the bottom cell of $M_2$ write the four homology generators
of $\Sigma W_2$ as $u,\ell,v,t$ in degrees $e,e+4,e+4,e+8$, respectively.
We use $\ell$ for the top cell in the first copy of $C$ and $v$
for the top cell in the second copy. A prime denotes the
corresponding generator on the upper cell of $M_2$.
For $g:P^k(2^{r+1})\to JW_2$ denote by $w_{12}(g)$ the coefficient of
$\Sigma^{-1}t\otimes\Sigma^{-1}u$ in the image of the top homology
generator of $P^k(2^{r+1})$ under $r_2\Sigma^\infty g$.
We identify $E_2^{0,t}(V)$ with the subspace of $H_t(V)$ annihilated
by the dual Steenrod squares $\Sq_*^i$ for $i>0$.

\begin{proposition}\label{prop:transfer}
Let $g:P^k(2^{r+1})\to JW_2$. If $r_1\Sigma^\infty g$ has filtration at least four and
$w_{12}(g)=1$, there exists
$\xi'\in E_2^{0,2e+8}(D_2(\Sigma W_2))$ with $d_2\xi'=0$ such that the
coefficient of $ut$ in $\xi'$ is one. Here $ut$ denotes the
image of $u\otimes t$ under $(j_{\Sigma W_2})_*$.
\end{proposition}

\begin{proof}
Let $T_0=\operatorname{cofib}(I^{\wedge3}\to\mathbb S)$ with the
map $T_0\to H$ induced by $I^{\wedge3}\to I$. The filtration of
$T_0$ from $I^{\wedge3}\to I^{\wedge2}\to I\to\mathbb S$ has three
quotients $H\wedge I^{\wedge j}$, $0\leq j\leq2$. A map inducing
zero on homology becomes null after smashing with $H$, hence also
after smashing with each quotient. By exactness, on smashing with
any filtration stage the map lifts into the preceding stage of the
target. Thus smashing with $T_0$ kills a composite of three such maps.

Apply the observation to $2^{r+1}=2\cdot2\cdot2^{r-1}$ and to
$j_{W_2}r_2\Sigma^\infty g$, which factors through three Adams
structure maps by Lemma~\ref{lem:comparison}. The top pinch
$T_0\wedge P^k(2^{r+1})\to\Sigma^k T_0$ therefore admits a section.
Lift $\Sigma^k(\mathbb S\to T_0)$ along the pinch to
$a:S^k\to T_0\wedge P^k(2^{r+1})$. Then
\[
 \bar w=(1\wedge r_2\Sigma^\infty g)a,\quad
                   (1\wedge j_{W_2})\bar w=0 .
\]
Under $T_0\to H$, $a$ represents the top homology generator, so the
coefficient of $\Sigma^{-1}t\otimes\Sigma^{-1}u$ in the reduction
of $\bar w$ is one.

Write $\sigma$ for the sign representation of $C_2$.
Smash the cofibration
$(C_2)_+\to S^0\to S^\sigma$ with $W_2^{\wedge2}$ and take
homotopy orbits. Since $(\Sigma W_2)^{\wedge2}=S^{1+\sigma}\wedge W_2^{\wedge2}$,
we obtain an exact sequence
\[
 \pi_{k+2}(T_0\wedge D_2(\Sigma W_2))\xrightarrow{\partial}
 \pi_k(T_0\wedge W_2^{\wedge2})\xrightarrow{(1\wedge j_{W_2})_*}
 \pi_k(T_0\wedge D_2W_2).
\]
Lift $\bar w$ along $\partial$ and apply $T_0\to H$ to obtain
$\xi'\in H_{k+2}(D_2(\Sigma W_2))$. To compute $\partial$ in
homology, split $H\wedge W_2$ as a wedge of suspensions of $H$
over $H$. Extension of scalars preserves smash products and homotopy
orbits, so the sequence splits over unordered pairs of generators.
For the pair $\Sigma^{-1}t,\Sigma^{-1}u$ the orbit is free, giving
\[
 0\longrightarrow\mathbb F_2\{ut\}
 \xrightarrow{\partial}\mathbb F_2^2
 \xrightarrow{(1,\;1)}\mathbb F_2\longrightarrow0 .
\]
Thus $\partial(ut)=(1,1)$ in the two orders, and the coefficient
of $ut$ in $\xi'$ is one.

Finally $k+2=2e+8$. The lift of $\xi'$ to
$\pi_{k+2}(T_0\wedge D_2(\Sigma W_2))$ makes $\xi'$ a cycle
through $d_2$ by \cite[(2.3.5) and Lemma~2.3.6(b)]{Ra86}.
Indeed, the composite $T_0\to H\to\Sigma I$ factors through
$\Sigma I^{\wedge3}$, so the Adams boundary of $\xi'$ lifts
to the third stage.
\end{proof}

\section{An Adams differential for an extended square}\label{sec:square}

We use the attaching map $\nu^2$ to compute $d_2$ on the classes
in $E_2^{0,2e+8}(D_2(\Sigma W_2))$ with $ut$ coefficient one.

\subsection{The zero line}

For homogeneous $x\in H_*(\Sigma W_2)$ we write the Dyer--Lashof
operations in lower indices as
\[
 Q_jx=Q^{|x|+j}x\in H_{2|x|+j}(D_2(\Sigma W_2)).
\]
We have $Q_0x=x^2$ and $Q_jx=0$ for $j<0$.
Products of distinct basis elements, together with $Q_j$ on basis
elements for $j\geq0$, form a basis for $H_*(D_2(\Sigma W_2))$
\cite[Proposition~1.3]{KM13}. We use the Nishida relations in the form
\begin{equation}\label{eq:nishida}
 \Sq_*^i Q_jx=\sum_{a\geq0}
       \binom{|x|+j-i}{i-2a} Q_{j-i+2a}\Sq_*^a x
\end{equation}
and the Cartan formula on products \cite[Section~4.3]{KM13}.
On the Moore factor $\Sq_*^1$ sends the upper generator to the
lower generator. On each copy of $C$, $\Sq_*^4$ sends the upper
generator to the lower generator.

\begin{lemma}\label{lem:zero}
For even $e$ we have
\[
 E_2^{0,2e+8}(D_2(\Sigma W_2))=\mathbb F_2\{\xi,\zeta\},\quad
          \xi=ut+\ell v,\quad \zeta=\ell^2+v^2.
\]
Moreover $\zeta$ is a permanent cycle.
\end{lemma}

\begin{proof}
In degree $2e+8$ the basis consists of
\[
           Q_8u,\quad Q_6u',\quad ut,\quad \ell^2,\quad
                                  \ell v,\quad v^2 .
\]
Only $Q_8u$ has nonzero image under $\Sq_*^1$, namely $Q_7u$.
Among the remaining generators only $Q_6u'$ has nonzero image
under $\Sq_*^2$. By \eqref{eq:nishida},
\[
 \Sq_*^2 Q_6u'=Q_6u+\binom{e+5}{2}Q_4u'.
\]
On the four products we obtain
\[
 \begin{array}{c|cccc}
            &ut&\ell^2&\ell v&v^2\\ \hline
 \Sq_*^4&u\ell+uv&0&u\ell+uv&0\\
 \Sq_*^8&u^2&u^2&u^2&u^2 .
 \end{array}
\]
Taking the common kernel gives the assertion on $E_2^{0,2e+8}$.
The suspension of $\delta$ in Lemma~\ref{lem:class}, followed by
inclusion of the bottom cell of $M_2$, realizes $\ell+v$.
Taking the smash square and applying $j_{\Sigma W_2}$ realizes $\zeta$.
\end{proof}

\subsection{The attaching map of a two-cell spectrum}

\begin{lemma}\label{lem:axes}
For even $e$ there is a map of spectra
\[
            S^{2e+1}\cup_{\nu^2}e^{2e+8}\longrightarrow D_2(\Sigma W_2)
\]
which sends the bottom and top homology generators to $Q_1u$
and $ut+\ell v$, respectively.
\end{lemma}

\begin{proof}
Apply the cofiber sequence for a composite to the top pinch
$C\to S^4$ followed by $\Sigma^4\iota:S^4\to\Sigma^4 C$.
We obtain
\[
 S^1\longrightarrow\operatorname{cofib}((\Sigma^4\iota)\circ
 \mathrm{pinch})\longrightarrow S^8\xrightarrow{\partial}S^2 .
\]
Both maps in the boundary $S^8\to S^5\to S^2$ are suspensions of
$\nu$ up to sign. Thus the attaching map is $\nu^2$.

Use $1_C\wedge\delta$ from Lemma~\ref{lem:class} to form
\[
 \Sigma^{2e+4}C\longrightarrow\Sigma^{2e}C^{\wedge3}
 \longrightarrow(\Sigma W_2)^{\wedge2}
 \xrightarrow{j_{\Sigma W_2}}D_2(\Sigma W_2).
\]
Place $C$ first, $\delta$ in positions two and four, and $\iota$
in position three, using both bottom Moore cells. The top generator
maps to $ut+\ell v$. Use the homotopy for
$\delta\circ\mathrm{pinch}$ chosen in Lemma~\ref{lem:class}.
Precomposition with the suspension of $(\Sigma^4\iota)\circ
\mathrm{pinch}$ then gives the difference of the two placements
of the input $w$
\[
       (\iota\wedge w,\iota\wedge\iota),\quad
       (\iota\wedge\iota,\iota\wedge w).
\]
A path in $EC_2$ lifting the one-cell of $\mathbb RP^\infty$
from a vertex to its translate interchanges the two factors.
The switch of the two copies of $\mathbb R^e$ in the suspension
coordinates is joined to the identity in $SO(2e)$ since $e$ is even.
We thus obtain an extension over the suspended cofiber.

In the mapping cone of $\mathrm{pinch}:C\to S^4$ the cone on the
bottom sphere gives $S^1$ up to homotopy, since the quotient is
the cone of $1_{S^4}$. Hence the restriction of the extension to
$S^{2e+1}$ compares the interchange homotopy with the constant
homotopy used to cancel the equal restrictions in the construction
of $\delta$. The comparison factors through $D_2 S^e$.

View $D_2S^e$ as the Thom spectrum of the bundle over
$\mathbb RP^\infty$ associated to the switch on
$\mathbb R^e\oplus\mathbb R^e$. Over $\mathbb RP^1$ the chosen
path in $SO(2e)$ trivializes the bundle. Collapse the fibre over
the vertex. The constant homotopy and the path of rotations
disappear, while the interchange traverses the open one-cell
once with fibre degree one. Hence the induced map to
$S^1\wedge S^{2e}$ has degree one modulo two.
By the Thom isomorphism the inclusion
$\mathbb RP^1\to\mathbb RP^\infty$ induces an isomorphism on
mod~two Thom homology in degree $2e+1$. The generator maps to
$Q_1u$ under $D_2S^e\to D_2(\Sigma W_2)$.
\end{proof}

\begin{proposition}\label{prop:differential}
For $e\equiv0,2\pmod8$ we have
\[
             d_2\xi=(Q_1u)h_2^2\ne0
                    \quad\text{in } E_2^{2,2e+9}(D_2(\Sigma W_2)).
\]
\end{proposition}

\begin{proof}
In the sphere Adams spectral sequence $h_2$ detects $\nu$.
We have $h_2^2\ne0$ on $E_2$ by \cite[Theorem~1.2]{Li08}.
Multiplicativity rules out outgoing differentials on $h_2^2$,
and the only possible incoming differential has source
$E_2^{0,7}(\mathbb S)=0$.
Hence $h_2^2$ detects $\nu^2$ \cite[Chapters~2--3]{Ra86}.
The cohomology of
$S^{2e+1}\cup_{\nu^2}e^{2e+8}$ splits as a Steenrod module since
the degree difference seven is not a power of two.
Write $\iota_j$ for the generator in degree $j$. Then
$\iota_{2e+1}h_2^2\ne0$ on $E_2$ but the bottom inclusion kills
$\nu^2$ in homotopy. By naturality $\iota_{2e+1}h_2^2$ supports
no differential. The only possible incoming differential is
$d_2$ from $\iota_{2e+8}$. The map in Lemma~\ref{lem:axes} induces
the vertical maps on $E_2$.
\[
\renewcommand{\arraystretch}{1.28}
\begin{array}{c|ccc}
  (t-s,s) & (2e+8,0) && (2e+7,2)\\ \hline
  S^{2e+1}\cup_{\nu^2}e^{2e+8}
    &\iota_{2e+8}&\overset{d_2}{\longmapsto}&\iota_{2e+1}h_2^2\\
  \downarrow&\downarrow&&\downarrow\\
  D_2(\Sigma W_2)&\xi&\overset{d_2}{\longmapsto}&(Q_1u)h_2^2
\end{array}
\]

We verify nonvanishing in $D_2(\Sigma W_2)$ by pairing with the normalized
bar complex for
$\operatorname{Tor}^{\mathcal A}_*(\mathbb F_2,H^*(D_2(\Sigma W_2)))$.
Let $z_j=(Q_j u)^*$ and $z'_j=(Q_j u')^*$ denote the dual basis
elements. In a bar expression write $[a|b]$ for $[\Sq^a|\Sq^b]$.
Set $\alpha=\binom e2\bmod2$. Consider the bar chain
\begin{equation}\label{eq:bar}
\begin{aligned}
 &[4|4]z_1+[3|5]z_1+[2|\Sq^4\Sq^2]z_1\\
 &\quad+\alpha\big([4|3]z_2+[2|2]z_5+
              [1|\Sq^2\Sq^1]z_5+[1|\Sq^4\Sq^2]z_2\big).
\end{aligned}
\end{equation}
The bar boundary of $[a|b]z$ is $[\Sq^a\Sq^b]z+[\Sq^a]\Sq^b z$.
By the Adem relations the three adjacent products at $z_1$ in
\eqref{eq:bar} are
\[
 \Sq^7\Sq^1+\Sq^6\Sq^2,\quad \Sq^7\Sq^1,\quad \Sq^6\Sq^2 .
\]
The two products at $z_2$ are both $\Sq^5\Sq^2$, and the two
at $z_5$ are both $\Sq^3\Sq^1$.

For $j>0$ and $1\leq i\leq7$, dualizing \eqref{eq:nishida} gives
\[
 \Sq^i z_j=\binom{e+j}{i}z_{j+i}+
             \binom{e+j-1}{i-2}z'_{j+i-2},\quad
 \Sq^i z'_j=\binom{e+j+1}{i}z'_{j+i}.
\]
We omit terms with negative lower binomial index. Products cannot
contribute to positive lower indices, and a contribution from
$\Sq_*^4$ on a copy of $C$ would require $i\geq8$. Hence
\[
 \begin{aligned}
 \Sq^4 z_1=\alpha\Sq^3z_2&=\alpha z'_3,\quad \Sq^5z_1=0,\\
 \Sq^4\Sq^2z_1=\alpha\Sq^2z_5&=\alpha(z_7+z'_5),\\
 \alpha\Sq^2\Sq^1 z_5=\alpha\Sq^4\Sq^2z_2&=\alpha z'_6.
 \end{aligned}
\]
Thus the module actions cancel for each first bar entry.
Since $\Sq_*^1 Q_1u=e u^2=0$ and higher squares vanish by degree,
$Q_1u$ defines an $\mathcal A$-linear functional on cohomology.
Represent $h_2$ by the degree-four functional on the indecomposables
of $\mathcal A$ taking $\Sq^4$ to one. The bar cochain for
$(Q_1u)h_2^2$ applies the functional to both bar entries and
evaluates the last factor on $Q_1u$. Only $[4|4]z_1$ contributes,
giving one in both congruence classes.
\end{proof}

\begin{corollary}\label{cor:w}
Suppose $d\equiv0,3\pmod4$. If $g:P^k(2^{r+1})\to JW_2$ satisfies
$r_1\Sigma^\infty g\in F^4[P^k(2^{r+1}),W_2]_{\rm st}$, then $w_{12}(g)=0$.
\end{corollary}

\begin{proof}
If $w_{12}(g)=1$, then by Proposition~\ref{prop:transfer} and
Lemma~\ref{lem:zero} we have $\xi'=\xi$ or $\xi+\zeta$ with
$d_2\xi'=0$. Since $d_2\zeta=0$, we obtain $d_2\xi=0$,
contrary to Proposition~\ref{prop:differential}.
\end{proof}

\section{The coefficient of a spherical class}\label{sec:words}

Let $x\in\pi_k(X_{d+2}(2^r))$ satisfy $2^{r+1}x=0$. For any extension
$f:P^k(2^{r+1})\to JX_{d+1}(2^r)$ of the adjoint of $x$, form $g$
as in \eqref{eq:mapg}. We prove that
\begin{equation}\label{eq:coefficient}
                       w_{12}(g)=h_k(x)_{ccab}.
\end{equation}

\subsection{The cellular differential and the coproduct}

Choose cellular representatives with $\partial b=2^ra$,
$\partial z=2^rc$ and $\partial a=\partial c=0$ over $\Z$.
On words in $JX_{d+1}(2^r)$, $\partial$ acts as a graded derivation.
Write $y,T$ for the images under $f$ of the bottom and top
cellular generators of $P^k(2^{r+1})$. Then
$\partial T=2^{r+1}y$ and $y\bmod2=h_k(x)$.
Since
\[
                   3(d+5)<k-1<k<5d,
\]
only words of length four occur. A word of degree $k$ has exactly
two upper Moore cells and two upper $C$-cells, since the additional
degree above $4d$ is ten.

We first read $w_{12}(g)$ on $T$ modulo two. A term using any position
twice factors through the reduced diagonal of $X_{d+1}(2^r)$. For the
remaining terms the two pairs are
\[
        (12,34),\quad(13,24),\quad(14,23).
\]
To give $\Sigma^{-1}t\otimes\Sigma^{-1}u$, the first pair must
have letters $cz$ and the second pair $ab$. Indeed $p$ collapses
the lower Moore cell and $\rho$ preserves the lower Moore cell
and kills the upper Moore cell in mod~two homology. Thus
\begin{equation}\label{eq:threepairs}
          w_{12}(g)=T_{czab}+T_{cazb}+T_{cabz}\pmod2.
\end{equation}

We have
\begin{align}
 T_{zcab}+T_{czab}+T_{cazb}-(-1)^d T_{cabz}
      &\equiv0\pmod4,\label{eq:primitive}\\
 T_{zcab}+(-1)^d T_{czab}+T_{ccbb}
      &=2y_{ccab}.\label{eq:boundary}
\end{align}
In fact, modulo four the cellular differentials vanish. The
generators of $X_{d+1}(2^r)$ and the top generator of $P^k(2^{r+1})$ are primitive
since $X_{d+1}(2^r)$ and $P^k(2^{r+1})$ are suspensions. Reading $z\otimes cab$ in
the reduced coproduct $\overline\Delta T$ gives \eqref{eq:primitive}.
Moving $z$ across $a$ or $c$ contributes sign $+1$ and moving
$z$ across $b$ contributes $-(-1)^d$. Reading $ccab$ in
$\partial T=2^{r+1}y$ over $\Z$ and dividing by $2^r$ gives
\eqref{eq:boundary}.

\subsection{Two congruences from the Hopf map}

\begin{lemma}\label{lem:nu}
We have
\[
 T_{ccbb}+T_{cazb}+T_{cabz}\equiv
 T_{czab}+T_{cbcb}+T_{cbaz}\equiv0\pmod4 .
\]
\end{lemma}

\begin{proof}
Apply $r_4$ to $f$ and use
$\Sigma^\infty X_{d+1}(2^r)\simeq\Sigma^d(M_{2^r}\wedge C)$.
Pinch to the top cells of the first $C$ and of the Moore factors
in positions $(3,4)$ or $(2,4)$. Multiply the remaining two Moore
factors by the unital multiplication. Desuspending by $4d+6$ and
using cellular approximation gives
\[
 P^4(2^{r+1})\longrightarrow M_{2^r}\wedge(C^{\wedge3})^{(4)}
                   \longrightarrow\bigvee_{j=1}^3\Sigma^4 M_{2^r},
\]
where the last map collapses the common bottom sphere of the
three copies of $C$.

Since $\pi_{-1}M_{2^r}=0$ and $2^{r+1}\pi_0M_{2^r}=0$, the top
pinch of $P^4(2^{r+1})$ identifies each component with an element
of $\pi_0M_{2^r}=\Z/2^r$. In order of the remaining
$C$-factors the components are the three terms of the first or
second sum, respectively, up to a common sign. Indeed, modulo
$2^r$ the projection $r_4$ preserves words of length four and the
two Moore units multiply to the unit. Only an even-dimensional
$C$-cell changes position within each triple.

The boundary restricts on each summand to $1_{M_{2^r}}\wedge\Sigma\nu$
and kills the composite. The top pinch induces an injection
$\pi_3M_{2^r}\to[P^4(2^{r+1}),\Sigma M_{2^r}]_{\rm st}$
since $2^r\mathrm{id}_{M_{2^r}}=0$. Thus the sum of each triple
annihilates the image of $\nu$ in $\pi_3M_{2^r}$. As $(\pi_3^S)_{(2)}=\Z/8\{\nu\}$, the Moore cofibration gives
order $\gcd(2^r,8)$ for the image, a multiple of four.
\end{proof}

\subsection{Recovering the coefficient of \texorpdfstring{$ccab$}{ccab}}

\begin{proof}[Proof of \eqref{eq:coefficient}]
Add the first congruence of Lemma~\ref{lem:nu} to
\eqref{eq:primitive} and subtract \eqref{eq:boundary}.
Modulo four we obtain
\[
  2T_{cazb}+(1-(-1)^d)(T_{czab}+T_{cabz})
                         \equiv 2y_{ccab}\pmod4 .
\]
Work now modulo two. Primitivity at $b\otimes caz$ gives
$T_{cabz}=T_{bcaz}+T_{cbaz}+T_{cazb}$. The antipode fixes $T$
and reverses words, so $T_{bcaz}=T_{zacb}$. By the second
congruence of Lemma~\ref{lem:nu} we obtain
\[
 T_{czab}+T_{cabz}
 =T_{cbcb}+T_{zacb}+T_{cazb}
 =(\partial T/2^r)_{cacb}=0 .
\]
Dividing the congruence modulo four by two and using
\eqref{eq:threepairs} gives
$h_k(x)_{ccab}=y_{ccab}=T_{cazb}=w_{12}(g)$ modulo two.
\end{proof}

\begin{proof}[Proof of Theorem~\ref{thm:criterion}]
By Lemma~\ref{lem:reduction}, $r_1\Sigma^\infty g$ has filtration
at least four. Thus Corollary~\ref{cor:w} and \eqref{eq:coefficient}
give $h_k(x)_{ccab}=0$ whenever $2^{r+1}x=0$.
For $x$ in Lemma~\ref{lem:class} we have $h_k(x)_{ccab}=1$,
so $2^{r+1}x\ne0$. Since $k\leq8d$, we conclude by Lemma~\ref{lem:upper}.
\end{proof}

\subsection{The cases \texorpdfstring{$d=11$ and $d=19$}{d = 11 and d = 19}}\label{subsec:small}

For $d=11,19$ the classes $h_1h_4^2$ and $h_1h_3h_5$ in internal
degrees $34$ and $42$, respectively, violate \eqref{eq:three}.
For $x$ in Lemma~\ref{lem:class} we can nevertheless remove the
terms of filtration less than four by a map into $W_2\subset JW_2$.
We first show why a correction on the top cell suffices.

\begin{lemma}\label{lem:pinch}
Suppose the adjoint $\widetilde x$ of $x$ in Lemma~\ref{lem:class}
extends to $f:P^k(2^{r+1})\to JX_{d+1}(2^r)$. Then
\[
 r_1\Sigma^\infty g=\rho\alpha\circ\mathrm{pinch}
       \quad\text{for some }\alpha\in\pi_k^S W_{2^r},
\]
where $\mathrm{pinch}:P^k(2^{r+1})\to S^k$ collapses the bottom sphere.
\end{lemma}

\begin{proof}
By exactness we need only prove
$(1\wedge p)r_2\Sigma^\infty\widetilde x=0$.
Let $\overline\Delta_B:B\to B^{\wedge2}$ be the reduced diagonal.
For maps $u,v:B\to JX_{d+1}(2^r)$, suppressing stabilization, we have
\[
 r_1(uv)=r_1u+r_1v,\quad
 r_2(uv)=r_2u+r_2v+(r_1u\wedge r_1v)\overline\Delta_B .
\]
Thus $r_1$ kills commutators and $r_2$ kills triple and
higher commutators. Applying the formulas on $X_{d+1}(2^r)\times A^{\times3}$
and using the suspension splitting gives $r_2 L'=0$.
Also $(1\wedge p)r_2 J(j)=0$ since $pj\simeq *$. As $P^{k-1}(2^r)$
is a suspension, the formula for $\widetilde x$ in
Lemma~\ref{lem:class} now gives
\[
 (1\wedge p)r_2\widetilde x\circ\mathrm{pinch}_{P^{k-1}(2^r)}=0 .
\]
Precomposition with the top pinch is injective since
$2^r\pi_{k-1}^S W_{2^r}=0$ by the Moore factor of $W_{2^r}$.
\end{proof}

\begin{lemma}\label{lem:correction}
For $d=11,19$ we have
\[
 \rho_*\pi_k^S W_{2^r}\subseteq F^3\pi_k^S W_2,\quad
 F^3\pi_k^S W_2/F^4\pi_k^S W_2\cong\mathbb F_2.
\]
A map of spaces $\beta:S^k\to W_2$ represents the generator
of the quotient.
\end{lemma}

\begin{proof}
Desuspend by $e-1$ to work in stem $e+7$ of $M_m\wedge C^{\wedge2}$
for $m=2^r,2$. Write $i_2:\mathbb S\to M_2$ for the bottom inclusion.
We use the following groups $E_2^{s,t}(V)$.
\[
\begin{array}{c|c|ccc}
 V&t-s&s=1&s=2&s=3\\ \hline
 \mathbb S&22,23,24,26,27,28&0&0&0\\
          &42,43,46,47&0&0&0\\
          &30&0&h_4^2&h_0h_4^2\\
          &31&h_5&h_0h_5&h_0^2h_5,\;h_1h_4^2\\
          &38&0&h_3h_5&h_0h_3h_5\\
          &39&0&0&h_1h_3h_5\\ \hline
 M_2&31&(i_2)_*h_5&0&(i_2)_*h_1h_4^2\\
    &39&0&0&(i_2)_*h_1h_3h_5
\end{array}
\]
For the sphere spectrum we use \cite[Theorems~1.2 and 1.3]{Li08}.
For $M_2$ the connecting homomorphism from the top cell is
multiplication by $h_0$. Since $h_0^2h_4^2$ and $h_0^2h_3h_5$
are nonzero, the top cell contributes nothing in stems $31,39$
through filtration three. On the bottom cell the connecting
homomorphism hits $h_0h_5$ and $h_0^2h_5$.

For $d=11$ the cofiber of $M_m\to M_m\wedge C^{\wedge2}$ gives
sphere stems $27,26,23,22$ in stem $31$ and $28,27,24,23$ in stem
$32$. By the table and the Ext exact sequence the inclusion induces
an isomorphism through filtration three in stem $31$ and an
injection in filtration three in stem $30$.
For $m=2^r$ the two cells of $M_m$ split on $E_2$, so
$d_2h_5=h_0h_4^2$ \cite[Section~1.2]{Mi12} remains nonzero on
the bottom cell. Thus $\pi_k^S W_{2^r}$ has filtration at least
two. Since filtration two vanishes for $W_2$ in stem $k$,
$\rho_*\pi_k^S W_{2^r}\subseteq F^3\pi_k^S W_2$.

For $d=19$ the top projection $M_2\wedge C^{\wedge2}\to\Sigma^8M_2$
induces an injection on $E_2$ in stem $47$ through filtration three.
The lower cells give stems $47,46,43,42$. The row for stem $39$
therefore gives $\pi_k^S W_2=F^3\pi_k^S W_2$.
Hence $\dim_{\mathbb F_2}E_2^{3,k+3}(W_2)\leq1$ in both cases.

We can also exclude incoming differentials. For $d=11$ the
preceding calculation in stem $32$ leaves only $h_5$ on the upper
cell of $M_2$ in filtration one, excluded by $h_0h_5\ne0$.
For $d=19$ the cells in stem $48$ give sphere stems
$48,47,44,43,40,39$, none of the form $2^j-1$.
Thus $E_2^{1,k+2}(W_2)=0$ for $d_2$, and $E_2^{0,k+1}(W_2)=0$
for $d_3$ since $k+1>\dim W_2$.

For the composition pairing in the Adams spectral sequence
we dualize the finite sources and apply \cite[Theorem~2.3.3]{Ra86}
to the evaluation map. Choose
\[
 a_4:S^{15}\longrightarrow M_2,\quad a_5:S^{31}\longrightarrow M_2
\]
lifting $\Sigma\sigma^2$ and $\Sigma\theta_4$ under the top pinch,
where $\sigma$ is the stable octonionic Hopf map and $\theta_4$
is a Kervaire invariant one element in stem $30$.
Graded commutativity gives $2\sigma^2=0$, and $2\theta_4=0$
by \cite[Section~5]{Xu16}. For $j=4,5$ the top projection of $a_j$
is detected by $h_{j-1}^2$ \cite[Section~1.3]{Mi12}.
Since $h_0h_{j-1}^2\ne0$, no class of filtration two projects to
$h_{j-1}^2$ on $E_2$. Thus $a_j$ has filtration one and is
detected by $(i_2)_*h_j$.

The stable complex Hopf map $\eta:S^1\to\mathbb S$ has order two,
so we can extend $\eta$ to $\bar\eta:\Sigma M_2\to\mathbb S$.
For $d=11$ take the composite
\[
 S^{31}\xrightarrow{\Sigma^{16}a_4}\Sigma^{16}M_2
 \xrightarrow{\Sigma^{15}\bar\eta}S^{15}
 \xrightarrow{a_4}M_2\longrightarrow M_2\wedge C^{\wedge2}.
\]
Each of the first three maps has filtration one. Indeed $\bar\eta$
induces zero on homology and $\bar\eta\circ\Sigma i_2=\eta$.
The product on $E_2$ is the image of $(i_2)_*(h_4h_1h_4)$
under the bottom inclusion, hence is nonzero.
After suspension by $23$ we realize the factors by
\[
 S^{54}\longrightarrow P^{40}(2)\longrightarrow S^{38}
       \longrightarrow P^{24}(2)\longrightarrow W_2 .
\]
Freudenthal applies since $54\leq2\cdot39-2$,
$40\leq2\cdot38-2$ and $38\leq2\cdot23-2$.

For $d=19$ lift $\Sigma^4\sigma$ and $\Sigma^4\bar\eta$ along
$C\to S^4$ to $\widetilde\sigma:S^{11}\to C$ and
$\widetilde{\bar\eta}:\Sigma^5M_2\to C$, respectively. Indeed $\nu\sigma=\nu\eta=0$
\cite[(1.1) and Proposition~1.1]{Ba17}, so $(\Sigma\nu)\circ\Sigma^4\bar\eta$ factors through
$S^6\to S^1$, which is null since $\pi_5^S=0$.
Take
\[
 i_2\wedge\widetilde\sigma\wedge(\widetilde{\bar\eta}\circ\Sigma^5a_5):
          S^{47}\longrightarrow M_2\wedge C^{\wedge2}.
\]
Both $\widetilde\sigma$ and $\widetilde{\bar\eta}$ induce zero
on homology and project to maps of filtration one, so both lifts
have filtration one. Under the top projection of $C^{\wedge2}$
the product on $E_2$ maps to $(i_2)_*(h_3h_1h_5)\ne0$, again by
$\bar\eta\circ\Sigma i_2=\eta$.
After suspension by $39$ we realize the composite by
\[
 S^{86}\longrightarrow\Sigma^{46}\mathbb HP^2
 \longrightarrow\Sigma^{31}(\mathbb HP^2)^{\wedge2}
 \longrightarrow W_2,
\]
where the first two maps represent
$\Sigma^{50}(\widetilde{\bar\eta}\circ\Sigma^5a_5)$ and
$\Sigma^{39}(\widetilde\sigma\wedge1_C)$, respectively.
Freudenthal applies since $86\leq2\cdot50-2$ and $54\leq2\cdot39-2$.

In each case the composite gives an integral map $\beta:S^k\to W_2$
since $W_2$ is $2$-local. The nonzero product in $E_2^{3,k+3}(W_2)$
supports no differential by multiplicativity and cannot be hit
by the vanishings above.
Hence $\Sigma^\infty\beta$ has filtration exactly three and
represents the generator of $F^3\pi_k^S W_2/F^4\pi_k^S W_2$.
\end{proof}

\begin{proof}[Proof of Theorem~\ref{thm:main}]
By Lemma~\ref{lem:upper}, $\mathrm{id}_{X_{d+2}(2^r)}$ has order
$2^r$. Since $k\leq8d$, we also have $2^{r+2}\pi_k(X_{d+2}(2^r))=0$.
For $d\equiv23,24\pmod{32}$
we apply Theorem~\ref{thm:criterion} using Lemma~\ref{lem:stems}.
For $d=11,19$ suppose $2^{r+1}x=0$
for $x$ in Lemma~\ref{lem:class}. By Lemmas~\ref{lem:pinch} and
\ref{lem:correction} we may choose $\epsilon\in\{0,1\}$ with
$\rho\alpha-\epsilon\Sigma^\infty\beta\in F^4\pi_k^S W_2$.
Let
\[
 g'=g-\epsilon\big(P^k(2^{r+1})\xrightarrow{\mathrm{pinch}}S^k
                         \xrightarrow{\beta}W_2\hookrightarrow JW_2\big).
\]
Then $r_1\Sigma^\infty g'$ has filtration at least four. Since
$P^k(2^{r+1})$ is a suspension and $r_2$ vanishes on $W_2$,
$w_{12}(g')=w_{12}(g)=1$ by \eqref{eq:coefficient}.
By Corollary~\ref{cor:w} we have $w_{12}(g')=0$, a contradiction.
Hence $x$ has order $2^{r+2}$. In all cases the direct summand
follows from the structure theorem for finite abelian groups.
\end{proof}

\section{The fourth stage of the configuration filtration}\label{sec:power}

Let $i_n:F_{\leq n}(X_d(2^r))\to\Omega^2X_{d+2}(2^r)$ denote scanning
on configurations of at most $n$ little squares labelled by $X_d(2^r)$,
with basepoint-labelled squares deleted. Write
\[
 Q_n=F_{\leq n}(X_d(2^r))/F_{\leq n-1}(X_d(2^r)),\quad
 p_n:F_{\leq n}(X_d(2^r))\longrightarrow Q_n.
\]
We first express the power map on $J_4X_{d+1}(2^r)$ in terms of
Samelson products. We then show that the double adjoint of $x$
in Lemma~\ref{lem:class} factors through $i_4$, even for $d=11$.

\subsection{The power map on the fourth James stage}

\begin{proposition}\label{prop:bracket}
Let $r\geq2$ and let $Y$ be a connected suspension with $2^r\mathrm{id}_{\Sigma Y}=0$.
Write $\iota_4:J_4Y\to JY$ for inclusion and
$\rho_4:J_4Y\to Y^{\wedge4}$ for the quotient.
Let $L=[[[1,2],3],4]$ and $M=[[1,2],[3,4]]$ be Samelson products
of the inclusion $Y\to JY$. Define
\[
 \theta=2^{r-1}\sum_{\tau\in\Sigma_3} L(1\wedge\tau):
                    Y^{\wedge4}\longrightarrow JY.
\]
If $f:B\to J_4Y$ satisfies $\overline\Delta_{J_4Y}f\simeq *$, then
\[
       2^{r+1}\iota_4 f=\theta\rho_4 f=2^{r-1} L\rho_4 f=2^{r-1}M\rho_4 f.
\]
In particular the formula holds for every co-H-space $B$.
\end{proposition}

\begin{proof}
By \cite[Theorem~1.3(2)]{GW06}, $2^{r+1}\iota_4=\theta\rho_4$.
Write $L[ijkl]$ for $L$ with the inputs in the indicated order
and extend linearly to sums of permutations, similarly for $M$.
Since $2^rL=2^rM=0$ by multilinearity, signs do not matter after
multiplication by $2^{r-1}$. Pair the six terms in $\theta$ by
their second input. Using $M=L-L[1243]$, we obtain
\[
          \theta=2^{r-1} M([1234]+[1324]+[1423]).
\]
We use the two sums of permutations
\[
 \begin{aligned}
 U_{1,3}&=[1234]+[2134]+[3124]+[4123],\\
 U_{3,1}&=[1234]+[1243]+[1342]+[2341].
 \end{aligned}
\]
Antisymmetry in the first two positions of $M$ yields the first
equality in
\begin{equation}\label{eq:shuffles}
 \theta=2^{r-1}(M+MU_{1,3})=2^{r-1}(L+LU_{3,1}).
\end{equation}
For the second equality replace $M[1423]$ by $-M[2314]$ and
expand $M$ in terms of $L$. The Jacobi identity gives
$L[2314]=L[1324]-L[1234]$.

We verify that $MU_{1,3}\rho_4$ and $LU_{3,1}\rho_4$ factor through
$\overline\Delta_{J_4Y}$. For $(i,j)=(1,3)$ or $(3,1)$ form
\[
 J_4Y\xrightarrow{\overline\Delta}J_4Y\wedge J_4Y
 \xrightarrow{H_i\wedge H_j}J(Y^{\wedge i})\wedge J(Y^{\wedge j})
 \longrightarrow J(Y^{\wedge4}).
\]
In the last map we concatenate all pairs of letters, one from each
word, in lexicographic order. Compose with the multiplicative
extension of $M$ or $L$, respectively. On $Y^{\times4}$ overlapping
subwords give null maps since $Y$ is a suspension. The four disjoint
pairs give precisely $U_{i,j}$. By the James splitting as in
Section~\ref{sec:homology}, both factorizations hold on $J_4Y$.
Precomposing \eqref{eq:shuffles} with $\rho_4 f$
proves the formula.
\end{proof}

\subsection{Lifting to the fourth configuration stage}

For $d=11$ the double adjoint of $x$ in Lemma~\ref{lem:class}
has degree $52$, whereas $Q_5$ begins in dimension $50$.
We use both splittings $5=1+4=2+3$ to lift through $i_4$.
The same argument works at every odd weight in the following range.

\begin{lemma}\label{lem:fourth}
Let $r\geq2$, $d\geq7$ and $3\leq n<d$ with $n$ odd. Then
\[
 (i_{n-1})_*:\pi_t F_{\leq n-1}(X_d(2^r))\longrightarrow
               \pi_t\Omega^2X_{d+2}(2^r)
\]
is surjective for $t\leq nd-2$.
\end{lemma}

\begin{proof}
For the space $\mathcal C_2(j)$ of $j$ ordered little squares we have
\[
 Q_j=\mathcal C_2(j)_+\wedge_{\Sigma_j}X_d(2^r)^{\wedge j}.
\]
Trivializing the ordering cover over the cells of the base gives
relative cells of dimension at least $j(d-1)$. Since
$t+1\leq nd-1<(n+1)(d-1)$, May's approximation theorem
\cite[Theorem~2.7]{Ma72} allows us to start with a map
$S^t\to F_{\leq n}(X_d(2^r))$. By homotopy excision
\[
 \pi_t(F_{\leq n}(X_d(2^r)),F_{\leq n-1}(X_d(2^r)))
             \longrightarrow\pi_t Q_n
\]
is an isomorphism. Indeed, the pair is $(n(d-1)-1)$-connected,
$F_{\leq n-1}(X_d(2^r))$ is $(d-2)$-connected and
$t\leq nd-2\leq(n+1)(d-1)-2$. We need only prove
$(p_n)_*=0$ on $\pi_t$.

Pinch each suspension label in $X_d(2^r)$ into two copies and
separate the two sets of squares. We obtain
\[
 F_{\leq n}(X_d(2^r))\longrightarrow
 \bigcup_{a+b\leq n}F_{\leq a}(X_d(2^r))\wedge F_{\leq b}(X_d(2^r))
 \hookrightarrow F_{\leq n}(X_d(2^r))^{\wedge2}.
\]
Both projections before passage to the smash product are homotopic
to the identity, so the composite is the reduced diagonal up to
homotopy. The inclusion induces an injection on $\pi_t$ since the
omitted cells start above $t+1$. Thus the first map kills $\pi_t$
since the reduced diagonal of $S^t$ is null for $t>0$.

Collapse the terms with $a+b<n$ and retain the summands
$Q_a\wedge Q_b$ with $a+b=n$ and $0<a<b$. Juxtapose the squares
on each summand to map back to $Q_n$. The resulting map out of
$F_{\leq n}(X_d(2^r))$ factors as $\mu p_n$ for a map
$\mu:Q_n\to Q_n$, and $(\mu p_n)_*=0$ on $\pi_t$.

Set $Q_0=S^0$. The mod~two homology of the free $E_2$-algebra
$\bigvee_{j\geq0}\Sigma^\infty Q_j$ on $\Sigma^\infty X_d(2^r)$
is graded by weight $j$. Separation of labels on all the quotients,
including the two terms of weights $(j,0)$ and $(0,j)$, defines
a multiplicative coproduct since separation commutes with
juxtaposition. On a class $v$ of positive weight $j$ the two
extreme terms are $v\otimes1+1\otimes v$, since each projection
after pinching the labels is homotopic to the identity.

By \cite[III, Theorem~3.1]{CLM76} and
\cite[Theorems~5.2 and 5.5, arXiv version]{La20}, we obtain the homology
from the letters of weight one by products, Browder brackets and
the top operation $v\mapsto Q^{|v|+1}v$. On a sum the top operation
adds only a Browder bracket as a cross term. The Leibniz and Cartan
formulas show that brackets with a product and top operations on
a product are decomposable. An expression of weight $j$ formed
from letters without products has degree at least $jd-1$. Indeed, letters start in degree
$d-1$, brackets add one to the sum of degrees and the top operation
doubles the degree and adds one. Thus every class of weight $n$
in degrees at most $nd-2$ is decomposable.

Filter by products of at least $l$ positive-weight factors.
On a product of $l\geq2$ homogeneous factors, any coproduct term
splitting a factor into two positive weights gives at least $l+1$
factors after juxtaposition. The other contributions to $\mu_*$
correspond to unordered partitions of the $l$ positions into two
nonempty sets. Since $n$ is odd, exactly one ordering has the
smaller weight on the left. By commutativity each partition gives
the original product, even for repeated factors. There are
$2^{l-1}-1$ partitions, an odd number. Thus $\mu_*$ is the
identity on each successive quotient. Since $l\leq n$, $\mu_*$
is an isomorphism in mod~two homology through degree $nd-2$.

The relative Serre spectral sequence gives finite $2$-groups
$\widetilde H_*(Q_n;\Z)$ since $\mathcal C_2(n)/\Sigma_n$ has
finite CW type and $\widetilde H_*(X_d(2^r)^{\wedge n};\Z)$
consists of finite $2$-groups. By the universal coefficient theorem
the integral relative homology of the mapping cylinder pair of
$\mu$ vanishes through degree $nd-2$. Relative Hurewicz gives
surjectivity of $\mu_*$ on $\pi_t Q_n$, hence bijectivity since
$\pi_t Q_n$ is finite. Now $(\mu p_n)_*=0$ implies $(p_n)_*=0$.
\end{proof}

Write $\mathrm{ev}_n:\Sigma F_{\leq n}(X_d(2^r))\to J_nX_{d+1}(2^r)$
for the factorization of the adjoint of $i_n$ obtained by slicing.
At each horizontal coordinate order the intervals in the vertical
slice from bottom to top. Use the local horizontal coordinate in
each square as the suspension coordinate of the label. An interval
entering or leaving the slice contributes the basepoint.
To compare with one-dimensional scanning, choose a continuous
function $\ell:X_{d+1}(2^r)\to[0,1]$ vanishing precisely at the
basepoint. For the resulting word $y_1\cdots y_j$, move the
intervals by linear interpolation of endpoints to consecutive
intervals of lengths $\ell(y_i)/(1+\sum_h\ell(y_h))$ starting
at zero. The resulting homotopy of loops respects deletion of
basepoint labels and ends at the James map.
Let $e_4$ be the map induced on the fourth quotients
(compare \cite[Lemma~1.3]{HWc20}). We obtain a commutative diagram
\[
\begin{tikzcd}
 \Sigma F_{\leq4}(X_d(2^r)) \arrow[r,"\mathrm{ev}_4"]
                      \arrow[d,"\Sigma p_4"']&
 J_4X_{d+1}(2^r) \arrow[d,"\rho_4"]\\
 \Sigma Q_4 \arrow[r,"e_4"'] &X_{d+1}(2^r)^{\wedge4}.
\end{tikzcd}
\]

\begin{corollary}\label{cor:scan}
Suppose $d=11,19$ or $d$ satisfies the hypotheses of
Theorem~\ref{thm:criterion}. Then
\[
   2^{r+1} i_3=0,\quad \operatorname{ord}(i_n)=2^{r+2}
                  \quad(4\leq n\leq7).
\]
With $Y=X_{d+1}(2^r)$ in Proposition~\ref{prop:bracket}, $\theta e_4$
has order two and $Le_4$ and $Me_4$ each have order $2^r$.
In particular $\theta$ does not extend over the cofiber of $e_4$.
\end{corollary}

\begin{proof}
By \cite[Theorem~1.3(1)]{GW06} and the factorization of the
adjoint of scanning, $2^{r+1}i_3=0$ and $2^{r+2}i_7=0$.
Since $k-2=4d+8\leq5d-2$, Lemma~\ref{lem:fourth} with $n=5$
lifts the double adjoint of $x$ in Lemma~\ref{lem:class} through $i_4$.
In the proofs of Theorems~\ref{thm:criterion} and \ref{thm:main}
we obtained $2^{r+1}x\ne0$. Hence $2^{r+1}i_4\ne0$, proving the order
assertions for $i_4,\ldots,i_7$.

Apply Proposition~\ref{prop:bracket} to $\mathrm{ev}_4$.
By adjunction,
\[
 0\ne 2^{r+1}\iota_4\mathrm{ev}_4
      =\theta e_4\Sigma p_4
      =2^{r-1}Le_4\Sigma p_4
      =2^{r-1}Me_4\Sigma p_4.
\]
Since $2\theta=2^rL=2^rM=0$, the asserted orders follow.
\end{proof}

\section{Cyclic summands for a fixed space}\label{sec:fixed}

For fixed $d\geq6$ we obtain the multiplicity $R_D$ by taking
retracts of $JX_{d+1}(2^r)$ for several odd lengths simultaneously.

\begin{theorem}\label{thm:retraction}
Let $r\geq2$ and $D>d\geq6$. For $s\geq1$ write $t_s=D-d-(2d+4)s$.
The space
\[
             \prod_{s:\;0\leq t_s\leq s}
                 \Omega\left(\bigvee_{\binom{s}{t_s}}X_{D+2}(2^r)\right)
\]
is a homotopy retract of $\Omega X_{d+2}(2^r)$.
\end{theorem}

\subsection{Simultaneous retractions}

Fix $s$ with $0\leq t_s\leq s$ and let $n=2s+1$, so $D=nd+4s+t_s$.
Index the summands of $U_n=\bigvee_{\binom{s}{t_s}}X_{D+1}(2^r)$ by
the subsets of $\{1,\ldots,s\}$ of size $t_s$. We construct maps
\[
                 U_n\xrightarrow{u}X_{d+1}(2^r)^{\wedge n}
                                   \xrightarrow{p}U_n.
\]
We specify the components stably and then use Freudenthal.

Use $\delta:S^4\to C^{\wedge2}$ of Lemma~\ref{lem:class} as
coevaluation. Indeed, the adjoint $\Sigma^4 DC\to C$, where $DC$
is the Spanier--Whitehead dual, induces an integral homology
isomorphism by the degrees $1,-1$, hence is an equivalence of
finite spectra. Dualizing the Moore cofibration gives
$DM_{2^r}\simeq\Sigma^{-1}M_{2^r}$. For both dualities, in mod~two
homology evaluation pairs the bottom and top generators in either
order and coevaluation gives the sum of the two orders by degree
and nonsingularity.

For a subset $I$ of size $t_s$, define the restriction
$u_I:X_{D+1}(2^r)\to X_{d+1}(2^r)^{\wedge n}$ using
$\Sigma^\infty X_{d+1}(2^r)\simeq\Sigma^d(M_{2^r}\wedge C)$. Place the original
$M_{2^r}\wedge C$ in the first position. For every $1\leq j\leq s$
insert the coevaluation of $C$ in positions $(2j,2j+1)$.
In the same two Moore positions insert the coevaluation of
$M_{2^r}$ if $j\in I$ and two bottom inclusions otherwise.
The inserted spheres account for $4s+t_s$ dimensions.

For a subset $J$ of size $t_s$, define the projection
$p_J:X_{d+1}(2^r)^{\wedge n}\to X_{D+1}(2^r)$ as follows. Retain the first $C$-factor
and evaluate the $C$-factors in positions $(2j,2j+1)$ for
$1\leq j\leq s$. For every $j\in J$ collapse the Moore factor
in position $n-2j$ to the top cell. Multiply all remaining
Moore factors from left to right using a fixed unital multiplication
\cite[Theorem~2(a)]{Ok84}. The argument uses only the unit identities.
The component maps specify stable maps $u$ and $p$, since a finite
wedge of spectra is also a product.

The bottom and top dimensions of $X_{d+1}(2^r)^{\wedge n}$ are $nd$ and
$n(d+5)$. For $d\geq6$ and $s\geq1$ we have
\[
 \begin{aligned}
    2nd-2-(D+5)&=nd-4s-t_s-7\geq0,\\
    2D-2-n(d+5)&=n(d-5)+8s+2t_s-2\geq0 .
 \end{aligned}
\]
Thus Freudenthal gives maps of spaces realizing $u$ and $p$.

Following \cite[Notation~1.5]{Wu98}, let
$\beta_n:X_{d+1}(2^r)^{\wedge n}\to X_{d+1}(2^r)^{\wedge n}$ be the iterated
commutator in the group ring of permutations acting on the
smash power. On reduced homology, $(\beta_n)_*$ takes
$x_1\otimes\cdots\otimes x_n$ to $[[\cdots[x_1,x_2],\ldots],x_n]$.
Since $\beta_n^2=n\beta_n$ and $n$ is odd, $(1/n)\beta_n$
is a homotopy idempotent at two. Denote the mapping telescope of $(1/n)\beta_n$ by $L_n(X_{d+1}(2^r))$.

\begin{lemma}\label{lem:letters}
On $\widetilde H_*(U_n)$ we have $(p\beta_n u)_*=\mathrm{id}$.
\end{lemma}

\begin{proof}
We compute $(p_J)_*(\beta_n)_*(u_I)_*$ for each $I,J$.
Write $w$ for the first letter and $T_j$ for the tensor of the
pair inserted in positions $(2j,2j+1)$. We suppress the suspension
coordinates in homology. Each $T_j=\sum_\alpha x_\alpha y_\alpha$
is invariant under interchange. For any preceding word $v$,
\[
 \sum_\alpha [[v,x_\alpha],y_\alpha]
                  =vT_j+T_jv
              \quad\text{over }\mathbb F_2,
\]
since the two middle sums cancel. Any term involving insertion
on the right ends in a complete pair. Evaluating the last two
$C$-factors gives zero, since evaluation after coevaluation has
value $1+1=0$ in $\mathbb F_2$. Only $T_s\cdots T_1 w$ remains.

On $T_s\cdots T_1w$ the evaluations in positions $(2j,2j+1)$
carry the $C$-coordinate of $w$ to position one by successive
duality identities, starting at the right. The pair $T_j$ occupies
positions $n-2j,n-2j+1$ and contains one upper Moore generator
precisely for $j\in I$. Thus the $t_s$ pinches in $p_J$ require
$J=I$ and select the upper generator first in each such pair.
Only units precede the Moore coordinate of $w$ in the multiplication.
Hence $(p_J\beta_n u_I)_*(w)$ equals $w$ for $J=I$ and zero otherwise.
\end{proof}

\begin{proof}[Proof of Theorem~\ref{thm:retraction}]
Since $(D-d)/(2d+5)\leq s\leq(D-d)/(2d+4)$, distinct lengths
$n<m$ satisfy $m<2n$. All lengths are odd and none divides another. By Wu's decomposition
\cite[Theorem~1.6]{Wu98} for the suspension $X_{d+1}(2^r)$,
at two we obtain a homotopy retraction
\[
 \prod_n J L_n(X_{d+1}(2^r))\longrightarrow JX_{d+1}(2^r)
 \longrightarrow \prod_n J L_n(X_{d+1}(2^r)).
\]
If necessary we may extend the finite list of lengths
by all sufficiently large primes and project onto the original
factors.

For each $n$ the composite
\[
 U_n\xrightarrow{u}X_{d+1}(2^r)^{\wedge n}
 \longrightarrow L_n(X_{d+1}(2^r))\longrightarrow X_{d+1}(2^r)^{\wedge n}
 \xrightarrow{p}U_n
\]
induces $(p\beta_n u)_*$ in mod~two homology since the two middle
maps split $(1/n)\beta_n$ at two. By Lemma~\ref{lem:letters}
the composite is a mod~two homology equivalence, hence a homotopy
equivalence since $U_n$ is simply connected with finite $2$-primary
reduced integral homology. Thus $JU_n$ is a homotopy retract of
$JL_n(X_{d+1}(2^r))$ at two. Both $JX_{d+1}(2^r)$ and $JU_n$ are
already $2$-local by the same homology condition on their
deloopings, so the product retraction holds integrally.
\end{proof}

\subsection{Multiplicity and the Hurewicz homomorphism}

\begin{proof}[Proof of Theorem~\ref{thm:fixed}]
By Theorem~\ref{thm:retraction} and the retraction from the loop
space of a finite wedge onto the product of the loop spaces,
$\Omega X_{d+2}(2^r)$ admits a homotopy retract with
\[
        \sum_{s:\;0\leq t_s\leq s}\binom{s}{t_s}
              =[z^{D-d}]\sum_{s\geq0}(z^{2d+4}+z^{2d+5})^s=R_D
\]
factors $\Omega X_{D+2}(2^r)$. We apply $\pi_{4D+9}$ and
Theorem~\ref{thm:main} to obtain the asserted direct summand.

The polynomial $1-z^{2d+4}-z^{2d+5}$ has a unique positive real
zero $\lambda_d^{-1}$ in $(0,1)$. Any zero of modulus at most
$\lambda_d^{-1}$ gives equality in the triangle inequality,
so both $z^{2d+4}$ and $z^{2d+5}$ must be positive real numbers.
The exponents are relatively prime. Hence $\lambda_d^{-1}$
is the unique zero of least modulus and is simple.
Expanding in partial fractions gives
\[
 R_D\sim c_d\lambda_d^{D-d},\quad
 c_d=\frac{\lambda_d+1}{(2d+4)\lambda_d+2d+5}.\qedhere
\]
\end{proof}

\begin{corollary}\label{cor:hurewicz}
Let $D>d\geq6$ and suppose that $D$ satisfies the hypotheses of
Theorem~\ref{thm:criterion} in place of $d$. For $m=4D+10$ we have
\[
 \dim_{\mathbb F_2}
 \frac{h_m(\pi_m(X_{d+2}(2^r)))}
      {h_m(\ker(2^{r+1}:\pi_m(X_{d+2}(2^r))\to\pi_m(X_{d+2}(2^r))))}\geq R_D.
\]
Moreover $\pi_m(X_{d+2}(2^r))$ contains $(\Z/2^{r+2})^{R_D}$ as a direct summand.
\end{corollary}

\begin{proof}
By naturality of the Hurewicz homomorphism the factor inclusions
and projections in the proof of Theorem~\ref{thm:fixed} induce
maps on the displayed quotients, since all preserve $\ker 2^{r+1}$.
In each factor the coefficient of $ccab$ detects the class of
Lemma~\ref{lem:class} in the quotient by Theorem~\ref{thm:criterion}.
Projection to the individual factors proves independence of the
$R_D$ images. Each class of order $2^{r+2}$ generates a direct
summand in the corresponding factor by the exponent formula
in Theorem~\ref{thm:criterion}.
\end{proof}

By Lemma~\ref{lem:stems}, for fixed $d$ the two lower bounds in
Corollary~\ref{cor:hurewicz} hold for a set of relative density
one in each of the progressions $m\equiv 6,10\pmod {16}$.
In particular $X_{d+2}(2^r)$ is $\Z/2^{r+2}$-hyperbolic in the
sense of \cite[Definition~1.1]{HW20}. Huang and Wu asked whether one can obtain exponential growth
in intervals of length linear in the dimension
\cite[Question~1.8]{HW20}. For $X_{d+2}(2^r)$ we obtain the lower
bound in a single degree in each interval.

\begin{corollary}\label{cor:gap}
Let $r\geq2$ and $d\geq6$. There exists $b_d>0$ such that for every
integer $j\geq1$ we can choose a degree $m$ with
\[
 j<m\leq j+256\dim X_{d+2}(2^r)
\]
for which both the multiplicity of $\Z/2^{r+2}$ in
$\pi_m(X_{d+2}(2^r))$ and the dimension of the quotient in
Corollary~\ref{cor:hurewicz} are at least $b_d\lambda_d^{j/4}$.
If $j\geq4(d+(2d+4)(2d+3))+10$, we may take $j<m\leq j+124$.
\end{corollary}

\begin{proof}
By Theorem~\ref{thm:fixed} the sequence
$R_D\lambda_d^{-(4D+10)/4}$ has a positive limit. Hence
\[
 b_d=\inf_{\substack{D>d\\R_D>0}} R_D\lambda_d^{-(4D+10)/4}>0.
\]
By Lemma~\ref{lem:stems} and Corollary~\ref{cor:hurewicz} we need
only find $D\equiv23,24\pmod{32}$ with $R_D>0$ and $m=4D+10$ in
the required interval, since $R_D\geq b_d\lambda_d^{m/4}$.

For arbitrary $j$ take $s=31+\lfloor j/(8d+16)\rfloor$ and choose
$0\leq t\leq31$ so that $D=d+(2d+4)s+t\equiv23\pmod{32}$.
Then $R_D\geq\binom st\geq1$ and
\[
 j<4D+10\leq j+252d+630<j+256(d+6).
\]

For $D-d\geq(2d+4)(2d+3)$ divide $D-d$ by $2d+4$ to obtain
\[
 D-d=(2d+4)s+t,\quad 0\leq t\leq2d+3\leq s.
\]
Again $R_D\geq\binom st\geq1$. The degrees $4D+10$ for
$D\equiv23,24\pmod{32}$ have successive gaps $4$ and $124$,
giving the shorter interval.
\end{proof}

\raggedbottom

\end{document}